\documentclass[a4paper,11pt]{article}
\usepackage[T1]{fontenc}
\usepackage[utf8]{inputenc}
\usepackage{authblk}
\usepackage[left=3.6cm, right=3.6cm, top=4.1cm, bottom=3.1cm]{geometry}
\usepackage{amsthm,amsmath,amssymb,bm} 
\usepackage{stmaryrd}
\usepackage{yhmath}
\allowdisplaybreaks
\usepackage{mathrsfs}
\usepackage{mathdots,mathtools}
\usepackage{boondox-cal} 
\usepackage{fancyhdr}
\usepackage{graphicx,subfigure,caption,epstopdf}
\graphicspath{{figure/}}
\usepackage{stmaryrd}
\usepackage{color}
\usepackage{enumerate}
\usepackage{enumitem}
\usepackage[framemethod=tikz]{mdframed} 
\usepackage{lipsum}
\usepackage{setspace,indentfirst}
\usepackage{float}
\usepackage{geometry} 
\usepackage[square, comma, sort&compress, numbers]{natbib}
\usepackage{changes}
\usepackage{hyperref}
\usepackage{chngcntr}
\usepackage{titlesec}
\usepackage{bm}
\usepackage[most]{tcolorbox}
\usepackage[hang,flushmargin]{footmisc}
\usepackage{caption}
\allowdisplaybreaks[4]

\definechangesauthor{red}
\colorlet{Changes@Color}{red}
\hypersetup{colorlinks=true,citecolor={black},linkcolor={black}}

\usepackage{letltxmacro} 
\LetLtxMacro{\amsmathcal}{\mathcal}
\usepackage{boondox-cal} 
\LetLtxMacro{\mathcal}{\amsmathcal} 
\DeclareMathAlphabet{\mathbcal}{U}{BOONDOX-cal}{m}{n}
\DeclareMathAlphabet{\mathcal}{OMS}{cmsy}{m}{n} 

\newtheorem{theorem}{Theorem}[section]
\newtheorem{definition*}{Definition}
\newtheorem{theorem*}{Theorem}
\newtheorem{lemma}[theorem]{Lemma}
\newtheorem{lemma*}{Lemma}
\newtheorem{proposition}[theorem]{Proposition}

\newtheorem{corollary*}{Corollary}
\theoremstyle{definition}

\newcounter{problemcounter}
\newtheorem{problem*}[problemcounter]{Problem}

\numberwithin{equation}{section}
\numberwithin{figure}{section}

\makeatletter

\newcommand{\Rmnum}[1]{\expandafter\@slowromancap\romannumeral #1@}
\makeatother

\allowdisplaybreaks[4]

\hypersetup{
	colorlinks=true,
	linkcolor=blue,
	filecolor=blue,
	urlcolor=blue,
	citecolor=blue,
}

\definecolor{uibpur}{HTML}{8A2BE2}
\definecolor{uiborg}{HTML}{FF4500}

\tcbuselibrary{breakable}
\newtcolorbox{mybox}{enhanced, boxrule=0pt, frame hidden, sharp corners, colback=blue!5!white, colframe=blue!5!white,breakable,left=0mm,right=0mm,top=0mm,bottom=0mm}

\DeclareSymbolFont{ugmL}{OMX}{mdugm}{m}{n}
\DeclareMathAccent{\wideparen}{\mathord}{ugmL}{"F3}

\titleformat*{\section}{\large\bfseries}
\titleformat*{\subsection}{\normalsize\bfseries}
\makeatletter
\g@addto@macro\bfseries{\boldmath}
\makeatother
\newcommand\keywords[1]{\textbf{Keywords:} #1}

\title{{\textbf{A Coarsely and Uniformly Universal Banach Space with Finite Cotype}}}
\author[1]{Lixin Cheng}
\author[2]{Chulei Liu\thanks{Corresponding author: Chulei Liu.}}
\affil[1]{School of Mathematical Sciences, Xiamen University, Xiamen, 361005, China}
\affil[2]{School of Mathematics and Statistics, Fuzhou University, Fuzhou 350108, China}

\date{}

\begin{document}
\maketitle
\footnote{\hspace{1.8em}E-mail addresses: lxcheng@xmu.edu.cn (L. Cheng), chuleiliu@fzu.edu.cn (C. Liu).}
\footnote{\hspace{1.8em}Supported by the National Natural Science Foundation of China, No. 12271453.}
\vspace{-20pt}
\begin{abstract}
	We construct a separable Banach space with finite cotype that is both coarsely and uniformly universal for separable metric spaces. The construction relies on a general cotype estimate: for every metric space $(\mathcal{M},d)$ and every $0<\alpha<1$, the Lipschitz-free space $\mathcal{F}^{(\alpha)}(\mathcal{M})\coloneqq\mathcal F(\mathcal{M},d^\alpha)$ has cotype $q$ for every $q>2/(1-\alpha)$, with a constant depending only on $\alpha$ and $q$. In particular, for each $0<\alpha<1$, every separable metric space admits an embedding into $\mathcal F^{(\alpha)}(c_0)$ that is both coarse and uniform.
	
	\vspace{5pt}
	\noindent\keywords{coarse embedding, uniform embedding, cotype, Lipschitz-free space, Banach space}
\end{abstract}
\thispagestyle{empty}
\section{Introduction}
{
	A metric space is called \textit{locally finite} if every ball of finite radius contains only finitely many points. Baudier, Lancien \cite{Ba1}, and Ostrovskii \cite{Os1} independently proved that Banach spaces with trivial cotype are Lipschitz universal for locally finite metric spaces. Baudier \cite{Ba2} subsequently established the converse. Thus a Banach space has trivial cotype if and only if every locally finite metric space admits a Lipschitz embedding into it. This raises a natural question: does either coarse universality or uniform universality for locally finite metric spaces already imply trivial cotype?
	\begin{problem*}\label{Prob A}
		Let $X$ be a Banach space.\vspace{-6pt}
		\begin{enumerate}
			\setlength{\itemsep}{-16pt}
			\item[(1)] If any locally finite metric space can be coarsely embedded into $X$, does $X$ fail to have nontrivial cotype?\\
			\item[(2)] If any locally finite metric space can be uniformly embedded into $X$, does $X$ fail to have nontrivial cotype?\\
		\end{enumerate}
		\vspace{-24pt}
	\end{problem*}
	
	Notice that Problem \ref{Prob A} is closely related to the cotype preservation under coarse embeddability and uniform embeddability into Banach spaces. The important breakthrough of Mendel and Naor on metric cotype \cite{Me1} in 2008 has made progress in this part of the work. For a Banach space $X$, we denote the infimum over all $q\in[2,+\infty]$ such that $X$ has cotype $q$ by $q_X$. Mendel and Naor \cite{Me1} drew the following results:
	\begin{theorem}[\cite{Me1}]\label{Theo 1.1}
		Let $X$ be a Banach space with nontrivial type. Assume that $Y$ is a Banach space which coarsely embeds into $X$. Then $q_Y\leq q_X$.
	\end{theorem}
	\begin{theorem}[\cite{Me1}]\label{Theo 1.2}
		Let $X$ be a Banach space with nontrivial type. Assume that $Y$ is a Banach space which uniformly embeds into $X$. Then $q_Y\leq q_X$.
	\end{theorem}
	Both theorems need to be established under the premise of having nontrivial type. And we want to know, for trivial cotype, is there corresponding preservation under coarse embeddability or uniform embeddability in the general case? This is the second problem we are interested in.
	\begin{problem*}\label{Prob B}
		Let $X$ and $Y$ be two Banach spaces and assume that $Y$ fails to have finite cotype.\vspace{-6pt}
		\begin{enumerate}
			\setlength{\itemsep}{-18pt}
			\item[(1)] If $~Y$ can be coarsely embedded into $X$, is $q_X=\infty$?\\
			\item[(2)] If $~Y$ can be uniformly embedded into $X$, is $q_X=\infty$?
		\end{enumerate}
	\end{problem*}
	A standard ultrapower argument shows that Problems \ref{Prob A}(1) and \ref{Prob B}(1) are equivalent. They are closely related to Question 8 of Eskenazis \cite{Es1}, which asks whether every separable metric space admits a coarse embedding into a Banach space of finite cotype. Moreover, by Rosendal's embedding theorem
	\cite{Ro1}, an affirmative answer to either of these problems would imply an affirmative answer to Problems \ref{Prob A}(2) and \ref{Prob B}(2), which are also equivalent. The negative answers to Problems \ref{Prob B}(1) and \ref{Prob B}(2) show that the nontrivial type assumptions in Theorems \ref{Theo 1.1} and \ref{Theo 1.2} cannot, in general, be omitted.
	
	We answer Eskenazis's Question 8 \cite{Es1} in the affirmative and all the other questions above in the negative. Our main result is as follows.
	\begin{theorem}[Main Theorem]\label{Theo1.3}
		There exists a separable Banach space with finite cotype that is both coarsely and uniformly universal for separable metric spaces.
	\end{theorem}
	Our counterexample is the Lipschitz-free space over the snowflaked
	metric space $(c_0,d_\infty^\alpha)$, where $0<\alpha<1$ and
	$d_\infty^\alpha(x,y)=\Vert x-y\Vert_{\infty}^{\alpha}$.
	In the following sections, we establish uniform cotype
	estimates for Lipschitz-free spaces over arbitrary snowflaked metric spaces.
	
	Throughout this paper, all Banach spaces are real. We follow Kalton's notation \cite{Ka1} for Lipschitz-free spaces.
	In particular, we write $\mathcal{F}^{(\alpha)}(\mathcal{M})$ for $\mathcal{F}(\mathcal{M},d^\alpha)$. We also set
	$\mathcal{F}_F(\mathcal{M})=\mathrm{span}(\delta(\mathcal{M}))$ for the metric space $(\mathcal{M},d)$ and denote by $C_q(X)$ the optimal
	Rademacher cotype $q$ constant of the Banach space $X$.
}
\section{Proof of the Main Theorem}
{
Since every separable metric space Lipschitz embeds into $c_0$ \cite{Ah1}, and every metric space embeds isometrically into its Lipschitz-free space via the Dirac map $\delta$, it suffices to ask whether $\mathcal F^{(\alpha)}(c_0)$ has finite cotype. We answer this question affirmatively by establishing the following more general cotype estimate for Lipschitz-free spaces over snowflaked metric spaces.
\begin{proposition}\label{Prop2.1}
	For $0<\alpha<1$ and $q>2/(1-\alpha)$, there exists $C_{\alpha,q}>0$ such that 
	$$ C_q(\mathcal{F}^{(\alpha)}(\mathcal{M}))\leq C_{\alpha,q}$$
	for every metric space $(\mathcal{M},d)$.
\end{proposition}
To prove the preceding result, it suffices to work with finitely supported elements $\mu\in\mathcal{F}_F(\mathcal{M})$. For $R>0$, define the metric $d_R$ on $\mathcal{M}$ by  $$d_R(x,y)=\min\{1,d(x,y)/R\},\qquad x,y\in\mathcal{M},$$ and set $$P_R(\mu)=\Vert \mu\Vert_{\mathcal{F}(\mathcal{M},d_R)},\qquad \mu\in\mathcal{F}_F(\mathcal{M}).$$
For convenience, we write $\Vert\mu\Vert_{\mathcal{F}_R}$ for $\Vert \mu\Vert_{\mathcal{F}(\mathcal{M},d_R)}$, $\Vert\mu\Vert_{\mathcal{F}^{(\alpha)}}$ for $\Vert\mu\Vert_{\mathcal{F}^{(\alpha)}(\mathcal{M})}$, $\Vert f\Vert_{\mathrm{Lip}_R}$ for $\Vert f\Vert_{\mathrm{Lip}_0(\mathcal{M},d_R)}$, and $\Vert f\Vert_{\mathrm{Lip}^{(\alpha)}}$ for $\Vert f\Vert_{\mathrm{Lip}_0^{(\alpha)}(\mathcal{M})}$. 
It is easy to see that 
\begin{align*}
P_R(\mu)&=\sup\{\vert\langle \mu,f\rangle\vert:\Vert f\Vert_{\mathrm{Lip}_R}\leq 1\}\\
&\leq \sup\{\vert \langle \mu,f\rangle\vert:\Vert f\Vert_{\mathrm{Lip}^{(\alpha)}}\leq R^{-\alpha}\}
=R^{-\alpha}\Vert \mu\Vert_{\mathcal{F}^{(\alpha)}},
\end{align*}
and
\begin{align*}
P_R(\mu)\leq \sup\{\vert\langle \mu,f\rangle\vert:\Vert f\Vert_{\infty}\leq 1\}=\Vert\mu\Vert_{\mathrm{TV}}
\end{align*}
where $\Vert \mu\Vert_{\mathrm{TV}}$ is the total variation of $\mu$. Let 
$$ Q_{\alpha}=\sum_{k\in\mathbb{Z}}2^{\alpha k}P_{2^k}.$$
\begin{lemma}\label{Lem2.2}
	For $0<\alpha<1$,
	$$ \frac{1}{2}\Vert\mu\Vert_{\mathcal{F}^{(\alpha)}}\leq Q_{\alpha}(\mu)\leq b_{\alpha}\Vert\mu\Vert_{\mathcal{F}^{(\alpha)}},\qquad \mu\in\mathcal{F}_F(\mathcal{M}),$$
	where 
	$$ b_{\alpha}=\frac{1}{1-2^{-\alpha}}+\frac{1}{1-2^{\alpha-1}}.$$
\end{lemma}
\begin{proof}
	Fix $0<\alpha<1$ and $\mu\in\mathcal{F}_F(\mathcal{M})$. 
	
	For each $k$, we can find $f_k\in \mathrm{Lip}_0(\mathcal{M},d_{2^k})$ such that $\Vert f_k\Vert_{\mathrm{Lip}_{2^k}}=1$ and $\langle \mu,f_k\rangle=\Vert \mu\Vert_{\mathcal{F}_{2^k}}=P_{2^k}(\mu)$. Then
	\begin{subequations}\label{Eq2.1}
		\begin{align}
		Q_{\alpha}(\mu)=\sum_{k\in \mathbb{Z}}2^{\alpha k}\langle \mu,f_k\rangle=\langle \mu,\sum_{k\in\mathbb{Z}}2^{\alpha k}f_k\rangle\leq \Vert\mu\Vert_{\mathcal{F}^{(\alpha)}}\cdot\left\Vert \sum_{k\in\mathbb{Z}}2^{\alpha k}f_k\right\Vert_{\mathrm{Lip}^{(\alpha)}}.\tag{2.1}
		\end{align}
	\end{subequations}
	For every pair $x,y\in\mathcal{M}$, there exists $m\in\mathbb{Z}$ such that $2^{m}\leq d(x,y)<2^{m+1}$. We have that
	\begin{align*}
	&\left\vert \sum_{k\in\mathbb{Z}}2^{\alpha k}(f_k(x)-f_k(y))\right\vert\\
	\leq&\sum_{k\in\mathbb{Z}}2^{\alpha k}\vert f_k(x)-f_k(y)\vert
	\leq\sum_{k\in\mathbb{Z}}2^{\alpha k}\min\{1,2^{-k}d(x,y)\}\\
	=&\sum_{k\leq m} 2^{\alpha k}+\sum_{k>m} 2^{(\alpha -1)k}d(x,y)\
	\leq\frac{2^{\alpha m}}{1-2^{-\alpha}}+\frac{2^{(\alpha-1)(m+1)}}{1-2^{\alpha-1}}d(x,y)\\
	\leq& \left[\frac{1}{1-2^{-\alpha}}+\frac{1}{1-2^{\alpha-1}}\right]d(x,y)^{\alpha}=b_{\alpha}d(x,y)^{\alpha}.
	\end{align*}
	Combining with \eqref{Eq2.1}, we obtain that $Q_{\alpha}(\mu)\leq b_{\alpha}\Vert \mu\Vert_{\mathcal{F}^{(\alpha)}}$.
	
	Choose $f\in \mathrm{Lip}_0^{(\alpha)}(\mathcal{M})$ such that $\Vert \mu\Vert_{\mathcal{F}^{(\alpha)}}=\langle \mu,f\rangle$ and $\Vert f\Vert_{\mathrm{Lip}^{(\alpha)}}=1$.
	For each $k\in\mathbb{Z}$, define $g_k:(\mathcal{M},d)\rightarrow \mathbb{R}$ by
	$$ g_k(x)=\inf\{f(y)+2^{(\alpha-1)k}d(x,y):y\in\mathcal{M}\},\qquad x\in\mathcal{M}.$$
	Let $\tilde{g}_k=g_k-g_k(0)$ for each $k\in\mathbb{Z}$.
	Clearly, the Lipschitz constant $\Vert \tilde{g}_k\Vert_{\mathrm{Lip}}=\Vert g_k\Vert_{\mathrm{Lip}}\leq 2^{(\alpha-1)k}$. Note that $f-g_k\geq 0$. For each $x\in\mathcal{M}$,
	\begin{align*}
	f(x)-g_k(x)&=\sup\{f(x)-f(y)-2^{(\alpha-1)k}d(x,y):y\in\mathcal{M}\}\\
	&\leq \sup\{d(x,y)^{\alpha}-2^{(\alpha-1)k}d(x,y):y\in\mathcal{M}\}.
	\end{align*}
 	The function $t\mapsto t^{\alpha}-2^{(\alpha-1)k}t$ attains its maximum on $[0,\infty)$ at the unique positive $t$ satisfying $\alpha t^{\alpha-1}=2^{(\alpha-1)k}$. A straightforward calculation gives $f-g_k\leq 2^{\alpha k}$. Then the pointwise nonincreasing sequence $\{g_k\}_{k\in\mathbb{Z}}$ satisfies $g_k-g_{k+1}\leq  2^{\alpha (k+1)}$ for each $k$. Moreover, $\{\tilde{g}_k\}_{k=0}^{-\infty}$ converges uniformly to $f$ as $k\rightarrow -\infty$; On the other hand, $\vert\langle \mu,\tilde{g}_k\rangle\vert\leq \Vert \mu\Vert_{\mathcal{F}}\Vert \tilde{g}_k\Vert_{\mathrm{Lip}}\leq 2^{(\alpha-1)k}\Vert \mu\Vert_{\mathcal{F}}\rightarrow 0$ as $k\rightarrow +\infty$.
 	Note that $\Vert \tilde{g}_k-\tilde{g}_{k+1}\Vert_{\mathrm{Lip}}\leq 2\cdot 2^{(\alpha-1)k}$. For $x,y\in\mathcal{M}$, we have that
 	\begin{align*}
 	&\left\vert [g_k(x)-g_{k+1}(x)]-[g_k(y)-g_{k+1}(y)]\right\vert\\
 	\leq &\begin{cases}
 	2^{\alpha (k+1)}\leq 2\cdot2^{\alpha k},& \text{ if }d(x,y)>2^{k},\\
 	2\cdot 2^{(\alpha-1)k}d(x,y),& \text{ if }d(x,y)\leq 2^k,
 	\end{cases}\\
 	\leq&2\cdot 2^{\alpha k}\min\{1,2^{-k}d(x,y)\}=2\cdot 2^{\alpha k} d_{2^k}(x,y).
 	\end{align*}
 	Thus, $\Vert \tilde{g}_k-\tilde{g}_{k+1}\Vert_{\mathrm{Lip}_{2^k}}\leq 2\cdot 2^{\alpha k}$ for each $k$. 
 	Therefore,
 	\begin{align*}
 	\Vert \mu\Vert_{\mathcal{F}^{(\alpha)}}&=\langle \mu,f\rangle\leq \sum_{k\in\mathbb{Z}}\vert \langle \mu, \tilde{g}_k-\tilde{g}_{k+1}\rangle\vert\leq \sum_{k\in\mathbb{Z}}\Vert \mu\Vert_{\mathcal{F}_{2^{k}}}\Vert \tilde{g}_k-\tilde{g}_{k+1}\Vert_{\mathrm{Lip}_{2^k}}\\
 	&\leq\sum_{k\in\mathbb{Z}}2\cdot 2^{\alpha k}\Vert \mu\Vert_{\mathcal{F}_{2^{k}}}=2Q_{\alpha}(\mu).
 	\end{align*}
 	The proof is complete.
\end{proof}
\begin{lemma}\label{Lem2.3}
	If $R/r\geq\sqrt{n}$, then every $\mu_1,\cdots,\mu_n\in\mathcal{F}_F(\mathcal{M})$ satisfies
	$$ \left(\sum_{k=1}^n P_R(\mu_k)^2\right)^{1/2}\leq 2e^{1/2}\mathbb{E}_{\varepsilon}\left(P_r\left(\sum_{k=1}^n\varepsilon_k\mu_k\right)\right),$$
	where $\varepsilon=(\varepsilon_k)_{k=1}^n$ is a Rademacher sequence.
\end{lemma}
\begin{proof}
	Pick $f_k\in \mathrm{Lip}_0(\mathcal{M},d_R)$ with $\Vert f_k\Vert_{\mathrm{Lip}_R}=1$ and $\langle \mu_k,f_k\rangle=P_R(\mu_k)$ for each $k=1,\cdots,n$. Let $\lambda=(\lambda_k)_{k=1}^n$ be a unit vector of $\ell_2^n$ and set $h_k=\lambda_kf_k$ for each $k$. Consider the mapping
	$H_{\varepsilon}:\mathcal{M}\rightarrow\mathbb{C}$ defined by
	$$ H_{\varepsilon}(x)=\prod_{k=1}^n(1+i\varepsilon_kh_k(x))$$
	for each $x\in\mathcal{M}$. And let $$G_{\varepsilon}:\mathcal{M}\rightarrow \mathbb{R},\qquad x\mapsto \frac{H_{\varepsilon}(x)-\overline{H_{\varepsilon}(x)}}{2i}.$$
	Note that
	\begin{align*}
	\mathbb{E}_{\varepsilon}(\varepsilon_k G_{\varepsilon}(x))=h_k(x)
	\end{align*}
	for every $x\in\mathcal{M}$ and $k=1,\cdots,n$.
	Then 
	\begin{subequations}\label{Eq2.2}
	\begin{align}
	\sum_{k=1}^n\lambda_k\langle \mu_k,f_k\rangle&=\sum_{k=1}^n\langle \mu_k,h_k\rangle=\sum_{k=1}^n\langle \mu_k,\mathbb{E}_{\varepsilon}(\varepsilon_kG_{\varepsilon})\rangle\notag\\
	&=\mathbb{E}_{\varepsilon}\langle\sum_{k=1}^n \varepsilon_k\mu_k,G_{\varepsilon}\rangle\leq \mathbb{E}_{\varepsilon}\left[P_r\left( \sum_{k=1}^n\varepsilon_k\mu_k\right)\cdot\Vert G_{\varepsilon}\Vert_{\mathrm{Lip}_r}\right]\tag{2.2}
	\end{align}
	\end{subequations}
	
	Next, we need to estimate $\Vert G_{\varepsilon}\Vert_{\mathrm{Lip}_r}$. Note that
	$$\vert H_{\varepsilon}(x)\vert\leq \prod_{k=1}^n\sqrt{1+h_k^2(x)}\leq \exp{\left(\sum_{k=1}^n\frac{h_k^2(x)}{2}\right)}=\exp{\left(\sum_{k=1}^n\frac{\lambda_k^2f_k^2(x)}{2}\right)}\leq e^{1/2}$$
	since $\sum_k\lambda_k^2=1$ and $\Vert f_k\Vert_{\infty}\leq 1$. Fix $x\neq y\in\mathcal{M}$. Define $\gamma_{\varepsilon}:[0,1]\rightarrow \mathbb{C}$ by
	$$ \gamma_{\varepsilon}(t)=\prod_{k=1}^n(1+i\varepsilon_k(th_k(y)+(1-t)h_k(x))).$$
	We have that
	$$ \gamma'_{\varepsilon}(t)=\sum_{k=1}^n(i\varepsilon_k(h_k(y)-h_k(x)))\cdot\prod_{j\neq k}(1+i\varepsilon_j(th_k(y)+(1-t)h_j(x))).$$
	By the same argument used to obtain $\vert H_{\varepsilon}\vert\leq e^{1/2}$,
	$$ \vert \gamma'_{\varepsilon}(t)\vert\leq e^{1/2}\sum_{k=1}^n\vert h_k(y)-h_k(x)\vert.$$
	Then
	\begin{align*}
	\vert G_{\varepsilon}(x)-G_{\varepsilon}(y)\vert\leq \vert H_{\varepsilon}(x)-H_{\varepsilon}(y)\vert=\left\vert\int_0^1 \gamma_{\varepsilon}'(t)dt\right\vert\leq e^{1/2}\sum_{k=1}^n\vert h_k(y)-h_k(x)\vert.
	\end{align*}
	And $$ \sum_{k=1}^n\vert h_k(y)-h_k(x)\vert=\sum_{k=1}^n\vert\lambda_k(f_k(y)-f_k(x))\vert\leq \sqrt{n}\sum_{k=1}^n\lambda_k^2\cdot\frac{d(x,y)}{R}=\frac{\sqrt{n}}{R}d(x,y).$$
	Thus, 
	$$\vert G_{\varepsilon}(x)-G_{\varepsilon}(y)\vert\leq 2e^{1/2}\min\left\{1,\frac{\sqrt{n}}{R}d(x,y)\right\}\leq 2e^{1/2}d_r(x,y).$$
	And further $\Vert G_{\varepsilon}\Vert_{\mathrm{Lip}_r}\leq 2e^{1/2}$.
	
	Combining \eqref{Eq2.2} with the upper bound of $\Vert G_{\varepsilon}\Vert_{\mathrm{Lip}_r}$ and taking the
	supremum over all unit vectors $\lambda\in\ell_2^n$
	completes the proof.
\end{proof}
\begin{proof}[Proof of Proposition \ref{Prop2.1}]
	Let $\mu_1,\cdots,\mu_n\in\mathcal{F}_F(\mathcal{M})$. Without loss of generality assume that $\{Q_{\alpha}(\mu_j)\}_{j=1}^n$ is nonincreasing. Let $l_j=\lceil \log_2{\sqrt{j}}\rceil$ for each $j=1,\cdots,n$.
	By Minkowski's inequality, Lemma \ref{Lem2.3} and Conditional Jensen's inequality, for each $j$ we have that
	\begin{align*}
	\sqrt{j}Q_{\alpha}(\mu_j)&\leq\left(\sum_{m=1}^j Q_{\alpha}(\mu_m)^2\right)^{1/2}\leq \sum_{k\in\mathbb{Z}} 2^{\alpha k}\left(\sum_{m=1}^j P_{2^k}(\mu_m)^2\right)^{1/2}\\
	&\leq 2e^{1/2}\sum_{k\in\mathbb{Z}} 2^{\alpha k}\mathbb{E}_{\varepsilon} P_{2^{k-l_j}}\left(\sum_{m=1}^j \varepsilon_m\mu_m\right)\\
	&\leq 2e^{1/2}\cdot 2^{\alpha l_j}\sum_{k\in\mathbb{Z}} 2^{\alpha k}\mathbb{E}_{\varepsilon} P_{2^{k}}\left(\sum_{m=1}^n \varepsilon_m\mu_m\right)\\
	&\leq 2^{1+\alpha}e^{1/2}j^{\alpha/2}\cdot \mathbb{E}_{\varepsilon} Q_{\alpha}\left(\sum_{m=1}^n\varepsilon_m\mu_m\right).
	\end{align*}
	Then
	\begin{align*}
	\left(\sum_{j=1}^n Q_{\alpha}(\mu_j)^q\right)^{1/q}&\leq 2^{1+\alpha}e^{1/2}\mathbb{E}_{\varepsilon} Q_{\alpha}\left(\sum_{m=1}^n\varepsilon_m\mu_m\right)\cdot\left(\sum_{j=1}^n j^{(\alpha-1)q/2}\right)^{1/q}\\
	&\leq \frac{2^{1+\alpha}e^{1/2}(1-\alpha)^{1/q}q^{1/q}}{((1-\alpha)q-2)^{1/q}}\mathbb{E}_{\varepsilon} Q_{\alpha}\left(\sum_{m=1}^n\varepsilon_m\mu_m\right).
	\end{align*}
	Combining Lemma \ref{Lem2.2} with the Kahane-Khintchine inequality, we obtain that
	\begin{align*}
	\left(\sum_{j=1}^n\Vert\mu_{j}\Vert_{\mathcal{F}^{(\alpha)}}^q\right)^{1/q}&\leq 2\left(\sum_{j=1}^n Q_{\alpha}(\mu_j)^q\right)^{1/q}\\
	&\leq \frac{2^{2+\alpha}e^{1/2}(1-\alpha)^{1/q}q^{1/q}}{((1-\alpha)q-2)^{1/q}}\mathbb{E}_{\varepsilon} Q_{\alpha}\left(\sum_{m=1}^n\varepsilon_m\mu_m\right)\\
	&\leq \frac{2^{2+\alpha}e^{1/2}(1-\alpha)^{1/q}q^{1/q}b_{\alpha}}{((1-\alpha)q-2)^{1/q}}\left(\mathbb{E}_{\varepsilon}\left\Vert \sum_{j=1}^n\varepsilon_j\mu_j\right\Vert_{\mathcal{F}^{(\alpha)}}^{q}\right)^{1/q}.
	\end{align*}
	Thus,
	$$ C_q\left(\mathcal{F}^{(\alpha)}(\mathcal{M})\right)\leq C_{\alpha,q}\triangleq \frac{2^{2+\alpha}e^{1/2}(1-\alpha)^{1/q}q^{1/q}}{((1-\alpha)q-2)^{1/q}}\cdot\left(\frac{1}{1-2^{-\alpha}}+\frac{1}{1-2^{\alpha-1}}\right).$$
	This completes the proof.
\end{proof}
\begin{proof}[Proof of Theorem \ref{Theo1.3}]
		Let $0<\alpha<1$.
		Consider the separable Lipschitz-free space $\mathcal{F}^{(\alpha)}(c_0)=\mathcal{F}(c_0,d_{\infty}^{\alpha})$, where $d_{\infty}^{\alpha}(x,y)=\Vert x-y\Vert^{\alpha}_{\infty}$ for $x,y\in c_0$. Since every separable metric space can be Lipschitz embedded into $c_0$ \cite{Ah1}, it also admits an embedding into $(c_0,d_{\infty}^{\alpha})$ that is both coarse and uniform. The fact that $(c_0,d_{\infty}^{\alpha})$ embeds isometrically into $\mathcal{F}^{(\alpha)}(c_0)$ immediately implies that $\mathcal{F}^{(\alpha)}(c_0)$ is both coarsely and uniformly universal for separable metric spaces. Proposition \ref{Prop2.1} yields that $\mathcal{F}^{(\alpha)}(c_0)$ has finite cotype. Thus, $\mathcal{F}^{(\alpha)}(c_0)$ is the desired space.
\end{proof}
}
\section*{Acknowledgments}
{{\small
		
		The authors gratefully acknowledge the support of the Functional Analysis Group at Xiamen University and the School of Mathematics and Statistics at Fuzhou University. The authors used GPT-6.2 to help develop the argument for Lemma \ref{Lem2.3}, and to edit and proofread the manuscript. The authors take full
		responsibility for the content of this paper.
}}

\bibliographystyle{plain}

\end{document}